\documentclass[12pt]{article}

\usepackage{hansonstyle}
\numberwithin{equation}{section}
\numberwithin{theorem}{section}

\newcommand{\Aff}{\text{Aff}}

\newcommand{\capp}{\text{cap}}

\newcommand{\fit}[1]{f^{(#1)}}

\newcommand{\DD}{\mathfrak{D}}

\newcommand{\cf}{\mathsf{C}}
\newcommand{\PCO}{\text{PCO}}

\def\GG{\mathcal{G}}
\title{Dynamical Schinzel--Zassenhaus for some postcritically bounded iterations of prime-power degree}
\author{Hanson Hao\thanks{\url{hhao@berkeley.edu}}}
\date{\today}

\begin{document}
\maketitle
\begin{abstract}
In this paper, we prove the dynamical Schinzel--Zassenhaus conjecture for a certain class of ``Lubin--Tate" postcritically bounded iterations of prime-power degree $p^f$. This extends work of \cite{DimitrovSchinzelZassenhaus}, \cite{HabeggerSchmidt1}, \cite{HabeggerSchmidt2} which resolves the conjecture in many postcritically finite cases. Our strategy is to follow the general argument of \cite{DimitrovSchinzelZassenhaus} and \cite{HabeggerSchmidt1}, but with extra arithmetic input at the prime $p$ via Lubin--Tate theory.
\end{abstract}

\section{Introduction}

In this paper, we will prove the dynamical Schinzel--Zassenhaus conjecture for certain postcritically bounded iterates, of prime-power degree, lifting a Frobenius map.

\subsection{(Dynamical) Schinzel--Zassenhaus conjecture}

The (classical) Schinzel--Zassenhaus conjecture, proved by Dimitrov in 2019 \cite[Theorem 1]{DimitrovSchinzelZassenhaus}, states the following:
\begin{theorem}[Dimitrov]\label{SZ}
Let $a$ be an algebraic integer of degree $n$ that is not 0 or a root of unity. Then$$\log\max_{\sigma:\Q(a)\hookrightarrow\C}\abs{\sigma(a)}\geq\frac{\log2}{4n}.$$
\end{theorem}
Note that this is the best that one can hope for in terms of the asymptotic in $n$, as the example of $a=2^{1/n}$ shows.

We can make a natural generalization to the dynamical setting, as considered in work of Habegger--Schmidt \cite{HabeggerSchmidt1}. To start, we set up some notation. Let $K$ be a number field and let $f\in K[x]$ be a polynomial of degree $d\geq2$. Let $a\in\A^1(\ol K)$. Following \cite[Remark 3.30]{SilDynamics}, the \emph{local canonical height} (i.e. the \emph{Green's function}, or \emph{escape-rate function}), with respect to an embedding $\sigma: K(a)\hookrightarrow\C$, is defined as
\[
G_{f,\sigma}(\sigma(a))=\lim_{m\to\infty}\frac{1}{d^m}\log^+\abs{\fit{m}_\sigma(\sigma(a))}.
\]
Here, $f_\sigma$ is the polynomial $f$ considered with complex coefficients via $\sigma$. Moreover, by $\fit{m}$, we mean the $m$-th iterate of $f$ (for convenience, we define $\fit{0}$ to be the identity map). We also have a functional equation (\cite[Theorem 3.27]{SilDynamics})
\begin{equation}\label{funcEq}
G_{f,\sigma}(\sigma(f(a)))=d\cdot G_{f,\sigma}(\sigma(a)).
\end{equation}

Now we may state the \emph{Dynamical Schinzel--Zassenhaus} conjecture, following Habegger--Schmidt (cf. the discussion after \cite[Theorem 1.1]{HabeggerSchmidt1}; also see \cite[Conjecture 1.2]{canginiRelative}).
\begin{conjecture}[Dynamical Schinzel--Zassenhaus, after Habegger--Schmidt]\label{DynamicalSZ}
Let $K$ be a number field, and let $f\in\O_K[x]$ be a monic polynomial of degree $d\geq2$. Then there is a constant $C_0(f,K)>0$ such that if $a\in\ol{K}$ is integral over $\O_K$, not preperiodic for $f$, and $n\coloneqq[K(a):K]$, then
\[
\max_{\sigma: K(a)\hookrightarrow\C}G_{f,\sigma}(\sigma(a))\geq\frac{C_0(f,K)}{n}.
\]
\end{conjecture}
In the case $K=\Q$, $f(z)=z^2$, the conjecture becomes Theorem \ref{SZ}, hence the name of the conjecture. Again, this is the best that one can hope for in terms of the asymptotic in $n$, due to the functional equation (\ref{funcEq}): take any non-preperiodic integer, and look at a sequence of $f$-preimages.

\subsection{Main result}

Let's first make two definitions. 
\begin{definition}\label{LT}
Let $K$ be a number field and $\p$ a prime of $K$ lying over a rational prime $p$. Suppose the residue field of $\p$ has size $q$, $q$ a power of $p$. We say $f(x)\in\O_K[x]$ is \emph{Lubin--Tate (with respect to $\p$)} if the following conditions hold: $f$ is monic, $f(x)\equiv x^q\bmod\p$, and the normalized $\p$-adic valuation (where the valuation of a uniformizer at $\p$ is 1) $v_\p$ of $f'(0)$ is 1. Note that we do not require $f(0)=0$.
\end{definition}

\begin{definition}\label{quill}
Let $f(x)\in K[x]$ be a polynomial of degree $d\geq2$. As in \cite[(1.2)]{HabeggerSchmidt1}, we define the following quantity for any complex polynomial $\varphi(z)\in\C[z]$:
\begin{equation}
\cf(\varphi)\coloneqq\max\left(1,\sup_{z\in\C}\frac{\max(1,\abs{z})}{e^{G_\varphi(z)}}\right).
\end{equation}
By the properties of the local canonical height (\cite[Exercise 3.24]{SilDynamics}), $\cf(\varphi)$ is finite.

We say $f$ satisfies the \emph{quill hypothesis} (following \cite[pg. 2]{HabeggerSchmidt1}) if one of the following two conditions is satisfied:
\begin{enumerate}[(1)]
\item There is a complex embedding $\sigma_0:K\hookrightarrow\C$ and a fixed point $c$ of $\sigma_0(f)$ such that the conjugated polynomial $g_0(x)\coloneqq\sigma_0(f)(x+c)-c$ has postcritical set contained in a hedgehog with at most $Q$ quills, such that $Q\log\cf(g_0)<\log4$. Here, by \emph{hedgehog with $Q$ quills} we mean a compact subset of $\C$ which is the union of $Q$ radial line segments (i.e. segments of the form $[0,1]\cdot z=\{tz:t\in[0,1]\}$ for some $z\in\C$). These are finite topological trees whose complements in the Riemann sphere are simply connected.
\item There is a complex embedding $\sigma_0:K\hookrightarrow\C$ and a critical point $c$ of $\sigma_0(f)$ such that the conjugated polynomial $g_0(x)\coloneqq\sigma_0(f)(x+c)-c$ has postcritical set contained in a hedgehog with at most $Q$ quills, such that $Q\log\cf(g_0)<\log4$.
\end{enumerate}
We introduce $g_0$ so that either $g_0(0)=0$ or $g_0'(0)=0$, in which case the computations in \cite{HabeggerSchmidt1} may apply (see Remark \ref{HSExtension}).
\end{definition}

The goal of this paper is to prove Conjecture \ref{DynamicalSZ} for certain Lubin--Tate postcritically bounded iterates. That is:
\begin{theorem}[Theorem \ref{conclusionGen}]\label{main}
Let $p$ be a fixed rational prime and let $K$ be a number field with a unique prime $\p$ over $p$. Suppose a monic polynomial $f\in\O_K[x]$ satisfies the following:
\begin{enumerate}[(1)]
\item The iterate $f$ is Lubin--Tate with respect to $\p$. In particular, $\deg(f)=q$ is a power of $p$.
\item The iterate $f$ is \emph{postcritically bounded} at all complex embeddings of $K$ into $\C$ (we will review the terminology in Section \ref{notation}).
\item The iterate $f$ satisfies the \emph{quill hypothesis} of Definition \ref{quill}.
\item No critical point of $f$ is integral at $\p$. In particular, $f$ is not postcritically finite.
\end{enumerate}
Then Conjecture \ref{DynamicalSZ} holds for $f$.
\end{theorem}
We explain the motivation for the technical assumption (4) in the above Theorem. We are interested in $f$ that are postcritically bounded but not postcritically finite. Note that $f'(x)/q$ is monic and integral at all places not over $p$. Therefore if $f$ is not to be postcritically finite, then the Northcott property forces the existence of a critical point $c$ such that $c$ is not integral at $\p$, and this condition is also sufficient as $f$ is Lubin--Tate. Our assumption is a bit stronger: \textbf{every critical point $c$ of $f$ is not integral at $\p$}. In other words, for one (equivalently, any) extension of $\p$ to a splitting field of $f'$, none of the critical points are integral with respect to that place. Note that in the quadratic case, this assumption is invisible as there is only one critical point.

\begin{remark}\label{rmkReduction}
It suffices to prove Theorem \ref{main} under the assumption that the integral element $a\in\ol K$ satisfies $[K(a):K(f(a))]<q$. Indeed, for general $a$, we may replace $a$ with the first iterate $\fit{i}(a)$, $i\geq0$, such that $[K(\fit{i}(a)):K(\fit{i+1}(a))]<q$. Note that $\fit{i}(a)$ is preperiodic if and only if $a$ is. Otherwise, by assumption there is a positive constant $C_0$ depending only on $f$ and $K$ such that
\[
\max_{\sigma: K(a)\hookrightarrow\C}G_{f,\sigma}(\sigma(\fit{i}(a)))\geq\frac{C_0}{[K(\fit{i}(a)):K]}
\]
By the functional equation (\ref{funcEq}) and the fact that $[K(a):K(\fit{i}(a))]=q^i$ we get that
\[
\max_{\sigma: K(a)\hookrightarrow\C}G_{f,\sigma}(\sigma(a))\geq\frac{C_0}{[K(a):K]}
\]
as needed.

This assumption will be made in Sections \ref{GaloisIndex} and \ref{secFinal}.
\end{remark}

\begin{remark}
The condition (3) in Theorem \ref{main} can most likely be weakened, as in \cite{HabeggerSchmidt2}. However, because our analysis will be focused on the finite place $p$ as opposed to the archimedean places, we keep this assumption for convenience.
\end{remark}

\begin{example}\label{examples}
We give examples of $K$ and $f$ satisfying the hypotheses of Theorem \ref{main}.
\begin{enumerate}[(1)]
\item $K=\Q(\sqrt{2})$, $f(x)=x^2+\sqrt2x$.
\item More generally, $K=\Q(\zeta_{2^m}+\zeta_{2^m}^{-1})$ is the maximal real subfield of $\Q(\zeta_{2^m})$, $f(x)=x^2+(\zeta_{2^m}+\zeta_{2^m}^{-1})x$. Here, $m\geq3$ is an integer and $\zeta_{2^m}$ is a primitive $2^m$-th root of unity. Note that the $m=3$ case is (1).

In this case, under the real embedding induced by $\zeta_{2^m}\to e^{2\pi i/2^m}$, the orbit of the critical point of $f$ lies in $[-\cos(\pi/2^{m-1}),0]$.
\item A non-quadratic example is: $K=\Q(\pi)$ where $\pi$ is a root of the Eisenstein polynomial $y^3-3y^2+3$, $f(x)=x^3+\pi x$. The choice of critical point does not matter for the quill hypothesis. As a concrete example, consider the real embedding sending $\pi$ to the unique real root of $y^3-3y^2+3$ in $[-1,0]$. The forward orbit of either critical point $\pm\sqrt{-\pi/3}$ of $f$ remains in $[-1,0]\cup[0,1]$.

\item For an example with rational coefficients and non-prime degree, we can take $K=\Q(\zeta_3)$ and $f(x)=x^4+2x$. Here we need to take $K$ larger than $\Q$ so that $\deg(f)=4$ matches the size of the residue field at the unique prime over 2. Under the embedding $K\hookrightarrow\C$ given by $\zeta_3\mapsto e^{2\pi i/3}$, the forward orbit of the critical point $\zeta_3^k(-2)^{-1/3}$ remains in $[e^{2\pi i k/3}(-2)^{1/3},0]$ for $k=0, 1, 2$.
\end{enumerate}
\end{example}

\subsection{Previous work}

Previous work in the dynamical setting, such as \cite{HabeggerSchmidt1}, \cite{HabeggerSchmidt2} and \cite{canginiRelative}, has mostly focused on the case where $f$ is postcritically \emph{finite}, meaning that the critical points of $f$ are all preperiodic. For example, \cite[Corollary 1.4(i)]{HabeggerSchmidt1} proves the dynamical Schinzel--Zassenhaus conjecture for the iteration $f(x)=x^2-1$ (among other iterations of the form $f(x)=x^p+c$ for $p$ prime), and \cite{canginiRelative} proves a relative version over $\Q^{ab}$ for the same polynomial. \cite{HabeggerSchmidt2} then uses complex-dynamical \emph{Hubbard trees} to prove the dynamical Schinzel--Zassenhaus conjecture for a broader class of postcritically finite iterates. Our work extends these works by allowing certain postcritically \emph{bounded} $f$, meaning that under any embedding of $\ol K$ into $\C$, the forward orbit of any critical point of $f$ is bounded. In other words, we still retain the connectedness of the Julia sets of $f$, but we lose convenient integrality properties at $p$ which need to be overcome.

During the preparation of this paper, we were also made aware of the recent preprint \cite{MelloDobrowolski}, which establishes a Dobrowolski-type bound for the canonical height of polynomial iterates of ``Frobenius shape" without any PCB assumption.

\subsection{Proof strategy}

Let's briefly recall the proof strategy laid out in \cite{DimitrovSchinzelZassenhaus}. The proof can be roughly subdivided into three steps. First, we use a 2-adic integrality property of a power series defined by a square root of a polynomial $P$, which comes from a mod-4 congruence of certain auxiliary polynomials constructed from the conjugates of our algebraic integer $a$. The second step is to note that this power series analytically extends to a ``large enough" domain in $\P^1(\C)$, where by ``large enough" we mean that its complement is compact and small in a capacity-theoretic sense. In Dimitrov's work, the estimation of the capacity uses a theorem of Dubinin, applied to a connected tree/``hedgehog" compact connecting the roots of $P$; moreover the analytic extension condition comes for free because the complement of a compact connected tree in $\P^1(\C)$ is simply connected. The last step is to apply a rationality criterion of P\'olya--Bertrandias. A similar strategy is carried out in the aforementioned works of Habegger--Schmidt for certain families of PCF polynomials.

In our proof, we still follow the same general strategy, although at least the congruence step requires significant modification as we no longer have the necessary $p$-adic congruence that is crucial to the Dimitrov-style argument. Our first step will be to obtain a $\p$-adic congruence and apply the P\'olya--Bertrandias criterion to obtain a weak bound that is inverse-polynomial in the degree $n$. This is carried out in Section \ref{prelim}, largely following \cite{HabeggerSchmidt1}, and culminates in Proposition \ref{LT1Gen} and Corollary \ref{pPowerCor}. The importance of these bounds will be to isolate the study of certain quantities $s$ and $t$, which are the \emph{number (counted with appropriate multiplicity)} and \emph{last time} of degree drops \emph{divisible by $p$} in the (decreasing) tower of number fields over $K$:
\[
K(a)\supseteq K(f(a))\supseteq K(\fit2(a))\supseteq\ldots.
\]
We will review these notations shortly.

We then use the Lubin--Tate structure of $f$ to study the ramification over $p$ in this tower. By studying the Galois action on an inverse dynamical tree, we will show that if $t$ is large, then $K(\fit{t}(a))$ has large ramification at any prime over $p$ (Corollary \ref{ramCorGen}). This local computation is carried out in Section \ref{secLT}, where the idea is to construct a totally ramified subextension of a completion of $K(\fit{t}(a))$ over $K_\p$ via Lubin--Tate theory, and show that its degree is controlled by how ``large" the Galois action is. Finally, in Section \ref{secFinal} we exploit this by showing that if $t$ is larger than some absolute constant, then the large ramification forces a \emph{second} mod-$q^2$ congruence of auxiliary polynomials (Proposition \ref{miracleCongruence}). This allows us to apply the P\'olya--Bertrandias criterion again and deduce that having $t$ too large and $n\e(a)$ too small at the same time is incompatible with $[K(a):K(f(a))]<q$. Since we may assume that $[K(a):K(f(a))]<q$ as per Remark \ref{rmkReduction}, this completes the proof of Theorem \ref{main}.

\subsection{Notation and definitions}\label{notation}
For the rest of the paper, let $p$ be a fixed rational prime and $K$ a number field that has a unique prime $\p$ over $p$. Let $e_\p$ be the ramification index; let $f_\p$ be the degree of the residue field extension, so $e_\p f_\p=[K:\Q]$. Let $k\coloneqq K_\p$ and let $\pi\in K_\p$ be a uniformizer of this local field. We will use $e_\pi$ for $e_\p$ interchangeably, and likewise for $f_\pi$ and $f_\p$.

Following \cite[\S1,3]{HabeggerSchmidt1}, we define the \emph{postcritical set}
\[
\PCO^+(\varphi)\coloneqq\{\varphi^{(m)}(z):m\in\N, z\in\C,\varphi'(z)=0\}
\]
and
\[
\PCO^+_n(\varphi)\coloneqq\{\varphi^{(m)}(z):m\in\{1,\ldots,n\}, z\in\C,\varphi'(z)=0\}
\]
for its \emph{truncated} version. We say $\varphi$ is \emph{postcritically bounded (PCB)} (resp. \emph{postcritically finite (PCF)}) if $\PCO^+(\varphi)$ is bounded (resp. finite).

We keep the following assumptions for the rest of this paper: let $f$ be a monic polynomial of degree $q=p^{f_\p}$ with coefficients in $\O_K$, which is PCB at all complex places. It satisfies the four assumptions of Theorem \ref{main}.

Let $a\in\ol K$ be an arbitrary algebraic integer of degree $n$ over $K$. Write $a_i\coloneqq\fit{i}(a)$, $K_i\coloneqq K(a_i)$. Note that each $1\leq [K_{i-1}:K_i]\leq q$ for $i\geq1$; we say there is a \emph{$p$-drop} at \emph{time $i$} if the degree is divisible by $p$. Let $s_i\coloneqq v_p([K(a):K_i])$, so this counts the number of $p$-drops (with appropriate multiplicity) in the first $i$ iterates of $a$ under $f$. Since the $s_i$ are nondecreasing and bounded above by $\log_p(n)$, the sequence $\{s_i\}$ is eventually constant with limiting value $s$. Note that $[K_i:K]\leq n/p^{s_i}$. Moreover, there is a last time for which a $p$-drop occurs; we will call it $t$ (if there is no such last $p$-drop time, then take $t=0$). If we need to consider the values $s$ and $t$ for other algebraic integers $a'$ at once, we will write $s(a'), t(a')$ to differentiate them. This will only happen in Corollary \ref{pPowerCor} and Example \ref{noncongruence}.

Write
\[
\e(a)\coloneqq\max_{\sigma: K(a)\hookrightarrow\C}G_{f,\sigma}(\sigma(a)).
\]
Let
\[
P_i(x)\coloneqq\prod_{\sigma\in\Hom_K(K(a),\ol K)}(x-\fit{i}(\sigma(a)))\in\O_K[x]
\]
and let $P_i^*(x)\coloneqq x^{\deg(P_i)}P_i(1/x)$ be its reciprocal polynomial. In particular, $P\coloneqq P_0$ is the minimal polynomial of $a$ over $K$. 

Unless otherwise mentioned, any implicit constants in the statements and proofs depend only on $f$ and $K$, but not on any other quantities.

\subsection*{Acknowledgements}
I thank Vesselin Dimitrov for suggesting to me the question of dynamical Schinzel--Zassenhaus for non-PCF iterations. I thank both him, and my advisor Yunqing Tang, for their continued encouragement and suggestions during our many conversations about this work. I thank Wenqi Li for answering some questions about Lubin--Tate theory.

\subsection*{AI Disclosure}
A large language model\footnote{See Footnote 3 in \url{https://arxiv.org/pdf/2608.16066}.} was used for literature searches, proofreading, and mathematical discussions regarding Lubin--Tate theory. Specifically, it produced (3) in Example \ref{examples} and the proof of Proposition \ref{depthBoundGen}, the latter of which the author then cleaned up and rewrote. All other ideas and proofs in this paper are due solely to the author, and every single word in this paper is human-written.

\section{Preliminaries and capacity theory}\label{prelim}

In this section we collect basic facts on the arithmetic dynamics of our iteration that are needed for the proof.

Recall that Dimitrov's proof of the classical Schinzel--Zassenhaus conjecture crucially relies on a mod-4 congruence between (in our notation) $P_1$ and $P_2$ \cite[Lemma 2.1]{DimitrovSchinzelZassenhaus}. It was important to use $P_1$ and $P_2$ so that, after applying the P\'olya--Bertrandias rationality criterion to $\sqrt{P_2/P_1}$ and concluding that $P_1$ is a perfect square in the case where $a$ is wandering, one could replace $a$ with $f(a)$ and perform an inductive argument. In our case, we do not necessarily have this congruence, so we need to begin with something weaker. This weaker estimate is obtained in Proposition \ref{LT1Gen} and Corollary \ref{pPowerCor}.

\begin{lemma}\label{modPCongruence}
The congruence $P_{i+1}\equiv P_i\bmod\p^{i+1}$ holds for all $i\geq0$.
\end{lemma}
\begin{proof}
Consider an $\O_K$-polynomial $x^n+c_{n-1}x^{n-1}+\ldots+c_0=\prod^n_{i=1}(x-\beta_i)$. Then the coefficients $d_j$ of $\prod^n_{i=1}(x-f(\beta_i))$ are symmetric polynomials, with $\O_K$-coefficients, in the $\beta_i$. Therefore, the $d_j$ can be expressed as $\O_K$-polynomials $w_j$ in the $c_i$, and the $c_i$ are (up to sign) the elementary symmetric polynomials $(-1)^{n-j}e_{n-j}(\beta_1,\ldots,\beta_n)$ in the $\beta_i$. Mod $\p$ (in characteristic $p$) and using that $f(x)\equiv x^q\bmod\p$, we have
\[
d_j\equiv (-1)^{n-j}e_{n-j}(\beta_1^q,\ldots,\beta_n^q)\equiv (-1)^{n-j}e_{n-j}(\beta_1,\ldots,\beta_n)^q\equiv c_j^q\equiv c_j\bmod\p
\]
where the last equality follows from the fact that $\O_K/\p\cong\F_q$. Therefore $P_1\equiv P_0\bmod\p$ which is the $i=0$ case of the lemma. Moreover, for all $0\leq j\leq n-1$ we can write
\[
w_j(X_0,\ldots,X_{n-1})-X_j^q\in\p\O_K[X_0,\ldots,X_{n-1}].
\]
Next, suppose $(c_0,\ldots,c_{n-1})\equiv(c_0',\ldots,c_{n-1}')\bmod\p^m$ componentwise for $m\geq1$. Then $c_i^q-(c_i')^q=(c_i-c_i')(c_i^{q-1}+\ldots+(c_i')^{q-1})$ is divisible by $\p^m\cdot\p=\p^{m+1}$, because $c_i\equiv c_i'\bmod\p^m$ and the residue characteristic is $p$. It follows from the above expression for $w_j$ that $w_j(c_0,\ldots,c_{n-1})\equiv w_j(c_0',\ldots,c_{n-1}')\bmod\p^{m+1}$ for all $j$. Applying this to the congruence $P_1\equiv P_0\bmod\p$ inductively (i.e. a congruence of the vector of coefficients), we get the claim in the lemma.
\end{proof}

\begin{corollary}\label{modpiCorGeneral}
For $i\geq0$, set $r_i=\max(0,\floor{(i-e_\p+1)/e_\p})$. Then
\[
(P^*_{i+1}/P^*_i)^{1/p^{r_i}}\in\O_K\llbracket x\rrbracket.
\]
\end{corollary}
\begin{proof}
By Lemma \ref{modPCongruence}, we can compute $P^*_{i+1}/P^*_i\in 1+\p^{i+1}x\O_K\llbracket x\rrbracket$, so (assuming that $r_i\geq1$, without loss of generality) by definition of $r_i$ the power series is in $1+p^{r_i+1}x\O_K\llbracket x\rrbracket$, where we are using that $\p$ is the unique place above $p$. Next, from the discussion at \cite[(2.11)]{HabeggerSchmidt1} we see that $\sqrt[p]{1+p^2y}\in\Z\llbracket y\rrbracket$ is of the form $1+py\Z\llbracket y\rrbracket$, so $\sqrt[p]{P^*_{i+1}/P^*_i}\in1+p^{r_i}x\O_K\llbracket x\rrbracket$. By continuing to extract $p$th roots we can obtain a $p^{r_i}$-th root of $P^*_{i+1}/P^*_i$ which is an integral power series.
\end{proof}

The above Lemma \ref{modPCongruence} and Corollary \ref{modpiCorGeneral} will serve as the arithmetic input to our first use of the P\'olya--Bertrandias criterion. Before we do this, we review some basic definitions in capacity theory.

\begin{definition}\label{transfiniteDiameter}
Let $Z$ be a compact subset of $\C$, and let $n\geq2$. Define the \emph{$n$th diameter} of $Z$ to be
\[
\delta_n(Z)\coloneqq\sup\left\{\prod_{i<j}\abs{z_i-z_j}^{\frac{2}{n(n-1)}}:z_1,\ldots,z_n\in Z\right\}.
\]
The sequence $\delta_n(Z)$ is decreasing; denote its limit by $\capp(Z)$. We call $\capp(Z)$ the \emph{transfinite diameter} of $Z$.
\end{definition}
The reason for the notation is that by the Fekete--Szeg\"o theorem \cite[Theorem 5.5.2]{Ransford}, $\capp(Z)$ as defined above is equal to the potential-theoretic \emph{(logarithmic) capacity} of $Z$ (\cite[Definition 5.1.1]{Ransford}). So from now on we will simply refer to the capacity of a compact set in the plane.

We now record the P\'olya--Bertrandias rationality criterion, given in \cite[Theorem 5.4.6]{Amice}.

\begin{theorem}[P\'olya--Bertrandias rationality criterion]\label{PB}
Let $F$ be a number field, $S\subseteq M_{F,0}$ be a possibly empty finite subset of finite places. Let $\varphi(1/x)\coloneqq\sum_{n=0}^\infty c_nx^{-n}\in\O_{F,S}\llbracket 1/x\rrbracket$ be a power series. For every $v\in S$ suppose that $\varphi(1/x)$ converges on the disk $\abs{1/x}_v<R_v$ (for a place $v$ lying over a prime $l$, we normalize by $\abs{l}_v=l^{-[F_v:\Q_l]}$). Moreover, suppose for all embeddings $\sigma:F\hookrightarrow\C$, there is a compact subset $K_\sigma\subseteq\C$ such that $\P^1(\C)-K_\sigma$ is connected and the power series
\[
\varphi_\sigma(1/x)\coloneqq\sum_{n=0}^\infty\sigma(c_n)x^{-n}
\]
converges on an open neighborhood of $\infty$ and has analytic continuation to $\P^1(\C)-K_\sigma$. If
\[
\prod_{\sigma:F\hookrightarrow\C} \capp(K_\sigma)<\prod_{v\in S}R_v
\]
then $\varphi\in F(x)$; i.e. $\varphi$ is rational.
\end{theorem}
\begin{remark}
When $S=\emptyset$, we take $\prod_{v\in S}R_v$ in the above theorem to be 1. In the application in this paper, we will only need the $S=\emptyset$ case.
\end{remark}

We now perform the estimates at the infinite places of $K$. For this we will need the quill hypothesis.

\begin{remark}
As is remarked on \cite[pg. 2]{HabeggerSchmidt1}, the quill hypothesis is in place to facilitate the complex-place estimate (via Dubinin's theorem on capacities of certain ``hedgehogs" as in \cite[Theorem 3]{DimitrovSchinzelZassenhaus}) and is conjecturally unnecessary. Indeed, \cite{HabeggerSchmidt2} uses a different construction via \emph{Hubbard trees} to replace the use of the quill hypothesis. We include the hypothesis only for convenience, since we are less focused on the complex-place estimate than the $p$-adic estimate.
\end{remark}

\begin{remark}\label{HSExtension}
We observe that \cite[Proposition 3.2]{HabeggerSchmidt1}, which we will apply in the proof of the below lemmas, also applies to a polynomial $h(x)\in\C[x]$ such that $h(0)=0$ (rather than their hypothesis $h'(0)=0$), all other hypotheses retained. Indeed, the proof only uses the hypothesis $h'(0)=0$ to ensure that $0$ is in the $h^{(n)}$-preimage of hedgehogs containing a truncated postcritical set, for any $n\geq0$. But if $h(0)=0$, this occurs anyways since hedgehogs contain 0 by definition.
\end{remark}

\begin{lemma}\label{GenCapacityLemma}
Suppose we have points $b_1,\ldots,b_m$ in $\C$ with $G_{\sigma_0(f)}(b_i)\leq H$ for some constant $H$, all $1\leq i \leq m$, and $\sigma_0:K\hookrightarrow\C$ as in the quill hypothesis. Then there is a positive $C_\capp^0=C^0_\capp(f,K)$, depending only on $f$ and $K$, such that the following is true: if $mH\leq C_\capp^0$, then there is a simply connected open neighborhood $U_{\sigma_0}\subseteq\P^1_\C$ of $\infty$ such that its complement $T_{\sigma_0}$ is compact, contains all the $b_i$, and has $\log\capp(T_{\sigma_0})<0$.
\end{lemma}
\begin{proof}
We may find a fixed point or critical point $c$ of $\sigma_0(f)$ such that $g_0(x)=\sigma_0(f)(x+c)-c$ satisfies the quill hypothesis (Definition \ref{quill}). Without loss of generality we may replace the $b_i$ with $b_i-c$ so that we can work with $g_0$ instead of $\sigma_0(f)$, i.e. $G_{g_0}(b_i-c)\leq H$ for all $i$ (the ultimate $T_{\sigma_0}$ will end up being a translated copy of the desired connected compact tree, but this does not affect capacity). By the quill hypothesis, the postcritical set of $g_0$ is contained in a hedgehog $\mathcal{H}(\gamma_1,\ldots,\gamma_Q)\coloneqq\bigcup^Q_{i=1}([0,1]\cdot\gamma_i)$ with $Q\log\cf(g_0)<\log4$. Of course, $\PCO_n^+(g_0)$ is contained in the same hedgehog for any $n\in\N$; we will choose $n$ in the next paragraph. For such an $n$, by omitting and shortening quills, we may assume without loss of generality that each $\gamma_i$ is of the form $g_0^{(n_i)}(c_{j_i})$, where $c_1,\ldots,c_r$ are the critical points of $g_0$ and $1\leq n_i\leq n$ for all $i$.

Pick a large enough power $q^l$ of $q$ such that $(\log\cf(g_0))(Q+1/q^l)<\log4$; note that $l$ only depends on $f$ and $K$. Apply \cite[Proposition 3.2]{HabeggerSchmidt1} with the $b_i$, $d=q$, and $n$ the unique positive integer such that $N\coloneqq q^n\in[q^lm, q^{l+1}m)$. We construct a simply connected open neighborhood $U_{\sigma_0}$ of $\infty$ such that its complement $T_{\sigma_0}$ is compact, contains all the $b_i$ and 0, and its capacity is
\begin{align*}
\capp(T_{\sigma_0})&\leq 4^{-\frac{1}{QN+m}}\max(\abs{\gamma_1},\ldots,\abs{\gamma_Q},\abs{g_0^{(n)}(b_1)},\ldots,\abs{g_0^{(n)}(b_m)})^{1/N}\\
&=4^{-\frac{1}{QN+m}}\max(\abs{g_0^{(n_1)}(c_{j_1})},\ldots,\abs{g_0^{(n_Q)}(c_{j_Q})},\abs{g_0^{(n)}(b_1)},\ldots,\abs{g_0^{(n)}(b_m)})^{1/N}.
\end{align*}
Since $\abs{g_0^{(n_i)}(c_{j_i})}\leq\cf(g_0)e^{q^{n_i}G_{g_0}(c_{j_i})}=\cf(g_0)$ because $g_0$ is PCB, and also
\[
\abs{g_0^{(n)}(b_i)}\leq\cf(g_0)e^{q^nG_{g_0}(b_i)}\leq\cf(g_0)e^{q^nH}
\]
for all $i$, we get
\begin{equation}\label{eq: sigma0CapacityPre}
\capp(T_{\sigma_0})\leq 4^{-\frac{1}{QN+m}}\cf(g_0)^{1/N}\exp(H).
\end{equation}
Hence
\begin{equation}\label{eq: sigma0Capacity}
N\log\capp(T_{\sigma_0})\leq-\frac{\log4}{Q+m/N}+\log\cf(g_0)+NH\leq-\frac{\log4}{Q+1/q^l}+\log\cf(g_0)+q^{l+1}mH.
\end{equation}
The sum of the first two terms is negative, so if $C_\capp^0$ is chosen small enough and $mH\leq C_\capp^0$, then the right-hand side is less than some fixed negative constant. Note that $C_\capp^0$ depends only on the data $Q, q, \cf(g_0)$, which are in turn dependent on $f$ and $K$ only.
\end{proof}

Fix a constant $C_\capp^0$ satisfying the above lemma for once and for all. For the rest of this section, temporarily denote by $B$ a positive constant, depending only on $f$ and $K$, such that for any $b_1,\ldots,b_m$ satisfying the hypotheses of the above lemma, the $T_{\sigma_0}$ as constructed by the lemma satisfies
\[
m\log\capp(T_{\sigma_0})\leq -B<0.
\]
Note that by (\ref{eq: sigma0Capacity}), we may take
\[
B=-q^{-(l+1)}\left(-\frac{\log4}{Q+1/q^l}+\log\cf(g_0)+q^{l+1}C^0_\capp\right),
\]
so it does not depend on $m$.

We need to do a similar computation for the other embeddings $\sigma\not=\sigma_0$, mimicking the proof of \cite[Theorem 4.4]{HabeggerSchmidt1}. Here we must use the PCB hypothesis for all embeddings $\sigma:K\hookrightarrow\C$.

\begin{lemma}\label{GenCapacityLemmaOther}
Let $\sigma\not=\sigma_0$ be an embedding of $K$ into $\C$. Suppose we have points $b_1,\ldots,b_m$ in $\C$ (which may depend on $\sigma$) with $G_{\sigma(f)}(b_i)\leq H$ for some constant $H$ and all $1\leq i \leq m$. Then there is a positive constant $C_{\capp}^\sigma\leq C_\capp^0$ depending only on $f, K, \sigma$ such that the following is true: if $mH\leq C_\capp^\sigma$, then there is a simply connected open neighborhood $U_\sigma\subseteq\P^1_\C$ of $\infty$ such that its complement $T_\sigma$ is compact, contains all the $b_i$, and $\log\capp(T_\sigma)<B/([K:\Q]m)$.
\end{lemma}
\begin{proof}
As in the proof of the previous Lemma \ref{GenCapacityLemma}, pick some critical point $c$ of $\sigma(f)$ and replace $\sigma(f)$ with $g_\sigma(x)=\sigma(f)(x+c)-c$ and the $b_i$ with $b_i-c$. Let $n$ be an arbitrary positive integer, so $\PCO^+_n(g_\sigma)$ is trivially contained in a hedgehog with at most $n(q-1)$ quills. Continuing to follow the proof of Lemma \ref{GenCapacityLemma}, apply \cite[Proposition 3.2]{HabeggerSchmidt1} with the $b_i$, $d=q$, and $Q=n(q-1)$. By the same argument we (using the PCB hypothesis again for the capacity estimate, analogously to the derivation of (\ref{eq: sigma0CapacityPre})) to construct a simply connected open neighborhood $U_\sigma$ of $\infty$ such that its complement $T_\sigma$ is compact, contains all the $b_i$ and 0, and its capacity is
\[
\capp(T_\sigma)\leq 4^{-\frac{1}{n(q-1)q^n+m}}\cf(g_\sigma)^{1/q^n}\exp(H).
\]
Hence
\[
\log\capp(T_\sigma)\leq-\frac{\log4}{n(q-1)q^n+m}+\frac{\log\cf(g_\sigma)}{q^n}+H\leq\frac{\log\cf(g_\sigma)}{q^n}+H.
\]
We can increase $n$ to a large enough value such that $\log\cf(g_\sigma)/q^n<B/(2[K:\Q]m)$ (this $n$ can depend on $\sigma$ which is harmless, since our $T_\sigma$ is allowed to depend on $\sigma$). Then if $C_\capp^\sigma$ is taken to be $\min(C_\capp^0,B/(2[K:\Q]))$ and $mH\leq C_\capp^\sigma$, we have
\[
\log\capp(T_\sigma)<\frac{B}{2[K:\Q]m}+\frac{B}{2[K:\Q]m}=\frac{B}{[K:\Q]m}.
\]
Note that $C_\capp^\sigma$ only depends on $C_\capp^0$, $B$, $K$, $\sigma$.
\end{proof}

\begin{corollary}\label{capacityProductCor}
Let $m\geq1$ be fixed. Suppose for each embedding $\sigma:K\hookrightarrow\C$, we have points $b_1^\sigma,\ldots,b_m^\sigma$ in $\C$ such that for each $1\leq i\leq m$, $G_{\sigma(f)}(b_i^\sigma)\leq H$ for some constant $H$. Then there is a positive constant $C_\capp$ depending only on $f$ and $K$ such that if $mH\leq C_\capp$, then for each $\sigma$ there is a simply connected open neighborhood $U_\sigma\subseteq\P^1_\C$ of $\infty$ such that its complement $T_\sigma$ is compact, contains all the $b_i^\sigma$, and moreover
\[
\prod_\sigma\capp(T_\sigma)<1.
\]
\end{corollary}
\begin{proof}
Take $C_\capp$ to be $\min(C^0_\capp,\min_\sigma(C^\sigma_\capp))$ where the $C^\sigma_\capp$'s are given as in Lemma \ref{GenCapacityLemmaOther}. Then by Lemma \ref{GenCapacityLemma} and Lemma \ref{GenCapacityLemmaOther}, we may construct the desired $T_\sigma$'s as in those lemmas, and the capacities satisfy
\begin{equation*}
\begin{split}
\log\capp(T_{\sigma_0})+\sum_{\sigma\not=\sigma_0}\log\capp(T_\sigma)&\leq\log\capp(T_{\sigma_0})+([K:\Q]-1)\frac{B}{[K:\Q]m}\\
&\leq\log\capp(T_{\sigma_0})+([K:\Q]-1)\frac{-\log\capp(T_{\sigma_0})}{[K:\Q]}\\
&<0.
\end{split}
\end{equation*}
\end{proof}

Having constructed the necessary compacts for use in the P\'olya--Bertrandias criterion, we will apply it to get a preliminary bound on $n\e(a)$ depending on $s$ and $t$.

\begin{proposition}\label{LT1Gen}
There is a constant $C_1>0$, depending only on $f$ and $K$, such that for all algebraic integers $a$, either
\[
n\e(a)\geq\frac{C_1}{p^{([K:\Q]-1)s}}
\]
or $a$ is preperiodic. Recall from Section \ref{notation} that $s=\lim_{i\to\infty}v_p([K_0:K_i])$.
\end{proposition}
\begin{proof}
For $i\geq1$, consider the sequences $\{r_i\}$ and $\{s_i\}$, where $r_i=\max(0,\floor{(i-e_\p+1)/e_\p})=\max(0,\floor{(i+1)/e_\p}-1)$. Since the $s_i$ are bounded there is a first index $j$ where $r_j>s_j$, so $r_j=s_j+1$ since $r_i$ increases by at most 1 at each step. Moreover, $j\equiv-1\bmod e_\p$, since the sequence $\{r_i\}$ only increases at indices that are $-1$ mod $e_\p$. At such a $j$, we have $r_j=(j+1)/e_\p-1$, so that
\[
j=e_\p r_j+e_\p-1=e_\p s_j+2e_\p-1\leq e_\p s+2e_\p-1.
\]
Now, $P_{j+1}^*(1/x)/P_{j}^*(1/x)$ has at most $2[K_j:K]$ \emph{distinct} zeroes and poles, each with escape at most $q^{j+1}\e(a)$. Choose a positive constant $C_1$ (depending only on $f$ and $K$) such that $2p^{2[K:\Q]}C_1<C_\capp$, where $C_\capp$ is as in Corollary \ref{capacityProductCor}. Then if $n\e(a)<C_1/p^{([K:\Q]-1)s}$, then
\begin{equation}\label{eq: escapeBound}
2[K_j:K]q^{j+1}\e(a)\leq 2\frac{n}{p^{s_j}}p^{f_\p(e_\p s_j+2e_\p)}\e(a)\leq 2p^{2[K:\Q]}np^{([K:\Q]-1)s}\e(a)<2p^{2[K:\Q]}C_1<C_\capp.
\end{equation}

Now we apply the P\'olya--Bertrandias criterion. By Corollary \ref{modpiCorGeneral},
\[
\left(\frac{P^*_{j+1}(1/x)}{P^*_j(1/x)}\right)^{1/p^{r_j}}\in\O_K\llbracket1/x\rrbracket.
\]
By (\ref{eq: escapeBound}) and the functional equation of the escape-rate function, the at most $2[K_j:K]$ branch points (including singularities) of this power series each have escape-rate at most $C_\capp/(2[K_j:K])$ under any of the archimedean embeddings of a Galois closure of $K(a)/K$ into $\C$. Using this, at any of the embeddings $\sigma$ of $K$, Corollary \ref{capacityProductCor} gives a connected compact tree $T_\sigma$, each containing all the zeroes and poles of $P^*_{j+1}(1/x)/P^*_j(1/x)$, such that the product of their capacities is strictly smaller than 1. The P\'olya--Bertrandias criterion implies that the above $p^{r_j}$-th root is a rational function in $K(x)$.

So either $a$ is preperiodic, or $P_j$ is a perfect $p^{r_j}$-th power. On the other hand, $a_j$ is a root of $P_j$ with multiplicity $n/[K_j:K]$, which is divisible by $p$ at most $s_j$ times. Since $s_j<r_j$ we cannot have the latter case, so $a$ is preperiodic.
\end{proof}

\begin{corollary}\label{pPowerCor}
Recall from Section \ref{notation} that the last $p$-drop (for our algebraic integer $a$) occurs at time $t$. Then for all algebraic integers $a$, either
\[
n\e(a)\geq\frac{C_1}{p^{\min(([K:\Q]-1)s,f_\p t-s)}}
\]
or $a$ is preperiodic.
\end{corollary}
\begin{proof}
If $a$ is not preperiodic, we have $n\e(a)\geq C_1/p^{([K:\Q]-1)s}$ from Proposition \ref{LT1Gen}. Then apply the same proposition to $a_t$. In that case, $s(a_t)=0$, $[K_t:K]\leq n/p^s$, and $\e(a_t)=q^t\e(a)$, so we get
\[
\frac{n}{p^s}\cdot q^t\e(a)\geq[K_t:K]\e(a_t)\geq\frac{C_1}{p^0}\Ra n\e(a)\geq\frac{C_1}{p^{f_\p t-s}}.
\]
Combining the two inequalities for $n\e(a)$ gives the proof.
\end{proof}

From the above Corollary we see that it suffices to bound one of $s, t, f_\p t-s$, uniformly in $a$, to complete the proof of Theorem \ref{main}. This will be the goal of the subsequent sections (namely, we will bound $t$).

\section{$p$-adic ramification via Lubin--Tate theory}\label{secLT}

\textbf{For this section we will assume that $a$ is wandering and $t\geq2$}.

The key result in this section is the lower bound on the ramification index over $p$ in terms of $t$ (Corollary \ref{ramCorGen}). To get this, we will first exploit that $f$ is Lubin--Tate in Section \ref{secSetup} to obtain Lemma \ref{GaloisIndexGen}, which bounds this ramification index below by the index of a certain subgroup arising from Galois automorphisms acting on an ``inverse dynamical tree." Then, in Section \ref{GaloisIndex} we show that this index is bounded below by an explicit function of $t$. This comes from a careful analysis of which Galois actions are permitted on this inverse tree, subject to the assumption in Remark \ref{rmkReduction} and the definition of $t$ as the last $p$-drop time.

\subsection{Setup}\label{secSetup}

Recall the notation $k=K_\p$, and as a uniformizer $\pi$ we may take the linear coefficient of $f$. Let $F=(K_t)_v$ where $v$ is a $p$-adic place of $K_t$. Let $L$ be the maximal unramified subextension of $F/k$, and let $\kappa_F$ be the residue field of $F$, which is equal to $\kappa_L$. We will use Lubin--Tate theory to study the ``inverse tree" of solutions to the equations $\fit{m}(x)=a_t$ for $0\leq m\leq t$ (recall from Section \ref{notation} that $a_t=\fit{t}(a)$). These form a $q$-ary tree with $a_t$ at the top (level 0), the $q$ solutions to $f(x)=a_t$ at level 1, the $q^2$ solutions to $\fit2(x)=a_t$ at level 2, and so on until level $t$.

\begin{remark}\label{sep}
Note that each $\fit{m}-a_t$ is a separable polynomial \emph{if $a$ is wandering}, so there really are $q^m$ distinct roots. Indeed, if $z$ is a multiple root, then by the chain rule some forward iterate of $z$ is a critical point of $f$. Also, $z$ is an algebraic integer since $f$ is monic and $a$ is an algebraic integer, so because $f$ is PCB, Northcott implies that $z$ is preperiodic. Hence $a_t$ (a forward iterate of $z$) is preperiodic, and so is $a$.
\end{remark}

We will now set up the notation used in the rest of the paper for the local calculations.

Because $f\bmod\p$ is the $q$th power map, which is an automorphism of $\kappa_F$, we deduce that all roots of $\fit{m}(x)=a_t$ (in some extension of $F$) reduce to the same element $\ol\gamma_m$ in $\kappa_F$. Therefore the solution set $S_m$ to $\fit{m}(x)=a_t$ is contained in $\gamma_m+\m_{\ol k}$ for some lift $\gamma_m\in\O_L$ of $\ol\gamma_m$. On the other hand, this $\gamma_m$ may not have positive valuation, so we cannot evaluate it under a Lubin--Tate formal group law associated to $f$, so our goal is to ``translate it out" and only retain the information of the \emph{differences} of elements in $S_m$, all of which lie in $\m_{\ol k}$.

The use of $\gamma_m$ will be to translate the roots $S_m$ of $\fit{m}(x)=a_t$ so that all roots land in $\m_{\ol k}$, upon which we can apply the formal group law and Lubin--Tate theory. In other words, we will produce a ``Lubin--Tate action" on the inverse tree of solutions to the equations $\fit{m}(x)=a_t$. Note that we need a ``relative" version of the Lubin--Tate theory, as in \cite{Yoshida}, with respect to an unramified extension of local fields, because $f$ may not be Lubin--Tate as a polynomial over $F$ ($\pi$ may not be a uniformizer and the cardinality of the residue field may not be $q$), but we want to act on the roots of an equation defined over $F$.

\begin{lemma}\label{liftChoiceGen}
Let $\varphi\in\Gal(L/k)$ be the unique automorphism lifting the Frobenius map $x\mapsto x^q$ in $\Gal(\kappa_L/\kappa_k)$. Then we may choose a unique lift $\gamma_t\in\O_L$ of $\ol\gamma_t$ such that $f(\gamma_t)=\varphi(\gamma_t)$.
\end{lemma}
\begin{proof}
Consider $\fit{d}(x)-x$ where $d=[L:k]$. Reducing mod $\pi$ (a uniformizer of $L$), this is $x^{q^d}-x$ which has derivative $-1$. So by Hensel's lemma, since every element in $\kappa_L$ satisfies this equation, we may uniquely lift $\ol\gamma_t$ to an element $\gamma_t\in\O_L$ which is a root of $\fit{d}(x)-x$. Note that $f(\gamma_t)=\varphi(\gamma_t)$, because both satisfy the polynomial $\fit{d}(x)-x\in k[x]$ and have the same reduction in $\kappa_L$, so the equality holds by the uniqueness of Hensel lifting.
\end{proof}
We then recursively define $\gamma_m\coloneqq f(\gamma_{m+1})$ for all $0\leq m\leq t-1$. Note that $\gamma_m$ lifts $\ol\gamma_m$ by definition, and by the same reasoning as above (i.e. looking at roots of the polynomial $\fit{d}(x)-x$), we have $f(\gamma_m)=\varphi(\gamma_m)$ for all $m$. We will only use $\gamma_t$ and $\gamma_{t-1}$ in the course of the proof.

Write $g(x)\coloneqq f(x+\gamma_t)-f(\gamma_t)$.
\begin{lemma}
The polynomial $g(x)$ is a relative Lubin--Tate power series for $L/k$.
\end{lemma}
\begin{proof}
Clearly $g(0)=0$ and $g(x)\equiv x^q\bmod\pi$. The linear coefficient is $f'(\gamma_t)$ which we want to show is a uniformizer of $\O_L$. Writing $f'(x)=q\prod^{q-1}_{i=1}(x-c_i)$ where the $c_i$ are the critical points of $f$, we have $v_\pi(f'(\gamma_t))=v_\pi(q)+\sum^{q-1}_{i=1}v_\pi(\gamma_t-c_i)=v_\pi(q)+\sum^{q-1}_{i=1}v_\p(c_i)$ by the assumption that none of the $c_i$'s are integral at $p$. The last sum is $v_\pi(f'(0))=1$.
\end{proof}

Let's now review the facts we need from the Lubin--Tate theory. Via \cite[Proposition 3.5]{Yoshida}, there is a (unique) one-dimensional formal group law $\GG\in\O_L\llbracket X,Y\rrbracket$ such that:
\begin{enumerate}[(1)]
\item $g(\GG(X,Y))=\GG^\varphi(g(X),g(Y))$ where $\GG^\varphi$ denotes $\GG$ but with $\varphi$ applied to each coefficient. Here, $\varphi\in\Gal(L/k)$ is again the unique automorphism lifting the Frobenius map $x\mapsto x^q$ in $\Gal(\kappa_L/\kappa_k)$.
\item $g\in\Hom_{\O_L}(\GG,\GG^\varphi)$, and it is equal to the action of $g'(0)$ (acting as a homomorphism $\GG\to\GG^\varphi$ defined over $\O_L$).
\end{enumerate}
There is an injective ring homomorphism $[\cdot]_\GG:\O_k\to\End_{\O_L}(\GG)$ as described in \cite[Corollary 3.7]{Yoshida}. Moreover, $u+_\GG v\coloneqq\GG(u,v)$ gives an abelian group structure on the maximal ideal $\m_{\ol k}\subset\O_{\ol k}$. So as an identity of formal power series and therefore on $\m_{\ol k}$, $g\circ[r]_\GG=[r]_{\GG^\varphi}\circ g$ for any $r\in\O_k$.

Write, as in \cite[Definition 3.9]{Yoshida},
\[
g_t\coloneqq g^{\varphi^{t-1}}\circ\ldots\circ g^\varphi\circ g\in\O_L[x].
\]
For each $1\leq i\leq q-1$, let $w_i(x)\in\O_K[x]$ be a polynomial such that $w_i(b)$ is the $i$th coefficient of $f(b+x)-f(b)$. So $w_i(\gamma_t)$ is the $i$th coefficient of $g$. Then
\begin{equation}\label{gTwistGen}
g^\varphi(x)=x^q+\sum_{i=1}^{q-1}w_i(\varphi(\gamma_t))x^i=x^q+\sum_{i=1}^{q-1}w_i(f(\gamma_t))x^i,
\end{equation}
so that
\[
f(\fit{m}(\gamma_t)+x)-\fit{m+1}(\gamma_t)=g^{\varphi^m}(x)
\]
for all $m$. Therefore
\begin{equation}\label{gjGen}
g_t(x)=\fit{t}(\gamma_t+x)-\fit{t}(\gamma_t)
\end{equation}
and in particular $S_t\coloneqq\{x\in\ol K:\fit{t}(x)=a_t\}$ is equal to $\{z+\gamma_t:g_t(z)=a_t-\fit{t}(\gamma_t)\}$. By definition of $\gamma_t$, all of the $z$'s solving $g_t(z)=a_t-\fit{t}(\gamma_t)$ lie in $\m_{\ol k}$.

Let $L^t_g$ be the splitting field of $g_t$ over $L$ and $\mu_{g,t}$ the roots of $g_t$ in $L^t_g$. The set $\mu_{g,t}$ with addition given by $+_{\GG}$ is then a free $\O_k/\pi^t$-module of rank 1 via its action by $[\cdot]_\GG$. Moreover, $\Gal(L^t_g/L)\cong\Aut_{\O_k}(\mu_{g,t})\cong(\O_k/\pi^t)^\times$ (\cite[Proposition 4.4]{Yoshida}). Next, note that because $g\in\Hom_{\O_L}(\GG,\GG^\varphi)$, all solutions to $g_t(z)=a_t-\fit{t}(\gamma_t)$ are of the form $(a-\gamma_t)+_\GG\zeta$ for a unique $\zeta\in\mu_{g,t}$, since $\#\mu_{g,t}=\#S_t=q^t$. Fixing some $\zeta_t\in\mu_{g,t}$ which generates $\mu_{g,t}$ as an $\O_k/\pi^t$-module for once and for all, we therefore have a bijective map of sets
\begin{equation}\label{psiDef}
\psi_t:\O_k/\pi^t\xra{\sim} S_t: r\mapsto \gamma_t+((a-\gamma_t)+_\GG[r]_\GG(\zeta_t))
\end{equation}
$S_t$ has an action by $\O_k/\pi^t\cong\mu_{g,t}$ through its action on solutions to $g_t(z)=a_t-\fit{t}(\gamma_t)$, so $\psi_t$ is actually an isomorphism of $\O_k/\pi^t$-\emph{torsors}.

We now pass to level $t-1$. Apply the map $g$ to the set $\mu_{g,t}$, so by definition of $g_t$ the image is contained in the set $\mu_{g^\varphi,t-1}=\{x:(g^\varphi)_{t-1}(x)=0\}$. But $g$ is $q$-to-one on $\m_{\ol k}$ (note that the critical points of $g$ are not integral because they are translates of the nonintegral critical points of $f$ by $\gamma_t\in\O_L$), so both the image and $\mu_{g^\varphi,t-1}$ have the same size $q^{t-1}$, which means they are equal. We may use $g(\zeta_t)$ as a generator of the free rank-1 $\O_k/\pi^{t-1}$-module $\mu_{g^\varphi,t-1}$ to similarly construct a bijective map
\[
\psi_{t-1}:\O_k/\pi^{t-1}\xra{\sim} S_{t-1}: r\mapsto\gamma_{t-1}+((a_1-\gamma_{t-1})+_{\GG^\varphi}[r]_{\GG^{\varphi}}g(\zeta_t))
\]
which is an isomorphism of $\O_k/\pi^{t-1}$-torsors. Moreover, there is a commutative diagram
\begin{center}
\begin{tikzcd}
\O_k/\pi^t\arrow[r,"\psi_t"]\arrow[d]&S_t\arrow[d,"f"]\\
\O_k/\pi^{t-1}\arrow[r,"\psi_{t-1}"]&S_{t-1}
\end{tikzcd}
\end{center}
as can be easily checked.

Finally, we need to discuss the Galois action on $S_t$. Let $G_F\coloneqq\Gal(\ol k/F)$. Then each $\sigma\in G_F$ acts as an $\O_k$-automorphism of $\mu_{g,t}$ since it fixes $g_t\in\O_L[x]$ and the power series $[r]_\GG$ for $r\in\O_k/\pi^t$ has coefficients in $\O_L$. Therefore $\sigma(\zeta_t)=[u_\sigma]_\GG\zeta_t$ for some $u_\sigma\in(\O_k/\pi^t)^\times$. Recalling now that $S_t$ is also isomorphic to $\O_k/\pi^t$ as $\O_k/\pi^t$-torsors, we compute
\begin{align*}
\sigma(\gamma_t+((a-\gamma_t)+_\GG[r]_\GG\zeta_t))&=\gamma_t+(\sigma(a-\gamma_t)+_\GG[r]_\GG\sigma(\zeta_t))\\
&=\gamma_t+((\sigma(a)-\gamma_t)+_\GG[ru_\sigma]_\GG\zeta_t).
\end{align*}
Since we saw in the discussion before (\ref{psiDef}) that $\sigma(a)-\gamma_t$, a root of $g_t(z)=a_t-\fit{t}(\gamma_t)$, can be written uniquely in the form $(a-\gamma_t)+_\GG[b_\sigma]_\GG\zeta_t$, we get that
\[
\sigma(\psi_t(r))=\gamma_t+((a-\gamma_t)+_\GG[u_\sigma r+b_\sigma]_\GG\zeta_t)=\psi_t(u_\sigma r+b_\sigma).
\]
Hence the action of $G_F$ on $S_t$ induces an action on $\O_k/\pi^t$ via affine-linear maps $r\mapsto u_\sigma r+b_\sigma$. Moreover, via the compatibility of the maps $\psi_t$, $\psi_{t-1}$ and the fact that $\sigma\in G_F$ commutes with $f$, the affine-linear actions of $G_F$ on $\O_k/\pi^t$ and $\O_k/\pi^{t-1}$ are equivariant with respect to the natural ring map $\O_k/\pi^t\to\O_k/\pi^{t-1}$.

Define $J_t$ to be the subgroup of units $u_\sigma$ obtained via the affine-linear action of $G_F$ on $S_t$.
\begin{lemma}\label{GaloisIndexGen}
Recall that $L^t_g$ is the splitting field of $g_t$ as in \cite[Definition 4.1]{Yoshida}. Then
\[
[(\O_k/\pi^t)^\times:J_t]=[F\cap L^t_g:L].
\]
In particular, $[(\O_k/\pi^t)^\times:J_t]$ divides $[F:L]=e(F/k)$.
\end{lemma}
\begin{proof}
Recall that $\Gal(L^t_g/L)\cong\Aut_{\O_k}(\mu_{g,t})\cong(\O_k/\pi^t)^\times$ by \cite[Proposition 4.4(iii)]{Yoshida}. Looking at the composition $G_F\to\Gal(L^t_g/L)\xra{\sim}(\O_k/\pi^t)^\times$ where the first map is restriction to $\Gal(L^t_g/F\cap L^t_g)\subseteq\Gal(L^t_g/L)$, it is by definition $\sigma\mapsto u_\sigma$. Galois theory then gives the equality, and the last sentence follows from the fact that $L$ is the maximal unramified subextension of $F/k$.
\end{proof}

\subsection{The index of Galois}\label{GaloisIndex}

Our goal will now be to prove that the index $[(\O_k/\pi^t)^\times:J_t]$ is large, forcing large ramification of $F/k$ by Lemma \ref{GaloisIndexGen}. \textbf{From now on we may assume without loss of generality that $[K_0:K_1]<q$, otherwise we can replace $a$ with the first iterate $\fit{i}(a)$ for which this is true, as explained in Remark \ref{rmkReduction}.} Of course we continue to assume that $a$ is wandering and $t\geq2$.

Write $A\subseteq\O_k/\pi^t$ for the image, under $\psi_t^{-1}$, of the subset of $\Gal(\ol K/K_t)$-conjugates of $a$ inside $S_t$. Then any nonempty fiber of the composite map $A\hookrightarrow\O_k/\pi^t\to\O_k/\pi^{t-1}$ has exactly $[K_0:K_1]<q$ elements. Also, by assumption on $t$, $p|[K_{t-1}:K_t]$, and $\fit{t-1}(\psi_t(A))$ contains $[K_{t-1}:K_t]$ roots of $f(x)=a_t$. This implies that the image of $A$ in $\O_k/\pi\cong\F_q$ has size divisible by $p$. The key in the remainder of the section will be to exploit these two properties of $A$ to study the Galois action on the inverse tree of solutions to the equations $\fit{m}(x)=a_t$, $0\leq m\leq t$. Here $A$ will lie at the bottom (level $t$) layer of this tree.

We set up some notation. Let $\Aff(\O_k/\pi^t)$ denote the group of invertible affine-linear maps with coefficients in $\O_k/\pi^t$. Let $H$ be the image of $G_F$ in $\Aff(\O_k/\pi^t)$, via the action described in Section \ref{secSetup}. Then let
\[
H_j\coloneqq\ker(H\to\Aff(\O_k/\pi^j))
\]
for each $1\leq j\leq t$, where the map is given by reducing coefficients mod $\pi^j$. We will in particular consider $H_{t-1}$. Its nontrivial elements are the nontrivial affine-linear maps that arise from Galois elements, whose actions are trivial mod $\pi^{t-1}$. Via composition of maps, we may consider $H_{t-1}$ as a $\F_p$-subspace (not necessarily an $\F_q$-subspace!) of $\F_q^2$. More concretely, any element of $H_{t-1}$ can be written as $r\mapsto(1+\pi^{t-1}c)r+\pi^{t-1}b$ for some $c,b\in\F_q$ (the lift does not matter since we are working in $\O_k/\pi^t$), so that $(c,b)$ is the corresponding element of $\F_q^2$.

\begin{definition}\label{depthGen}
The \emph{depth} $d$ of an (invertible) affine-linear map $r\mapsto ur+b$ on $\O_k$ is the minimal integer $d\geq0$ such that $ur+b$ is trivial mod $\pi^d$, but not trivial mod $\pi^{d+1}$. We will write it as $d(u,b)$.

By convention, $d(1,0)=\infty$ for the identity map.
\end{definition}
For instance, $H_{t-1}$ consists of the Galois-induced affine-linear maps of depth $t-1$ (by this we mean that we lift the coefficients of the affine-linear map from $\O_k/\pi^t$ to $\O_k$), along with the identity. Note that $d(u,b)=\min(v_\pi(u-1),v_\pi(b))$. 

\begin{lemma}\label{forbiddenSubgroup}
The $\F_p$-subspace $H_{t-1}\subseteq\F_q^2$ cannot contain the following $\F_p$-subspaces of $\F_q^2$:
\begin{enumerate}[(1)]
\item The subgroup of pure translations of depth $t-1$: $\{r\mapsto r+\pi^{t-1}b: b\in\F_q\}$.
\item For any $x_0\in\O_k$, the subgroup of dilations of depth $t-1$, centered at $x_0$: $\{r\mapsto (1+\pi^{t-1}c)r-\pi^{t-1}cx_0: c\in\F_q\}$.
\end{enumerate}
\end{lemma}
\begin{remark}\label{forbiddenRemark}
The two types of $\F_p$-subspaces listed above in fact are all the one-dimensional $\F_q$-subspaces of $\F_q^2$.
\end{remark}
\begin{proof}
Each $\sigma\in H_{t-1}$ acts trivially on $K_t\subseteq(K_t)_v=F$, so it permutes the elements of $A$; moreover by definition of $H_{t-1}$ we also have $\sigma(r)\bmod\pi^{t-1}=\sigma(r\bmod\pi^{t-1})=r\bmod\pi^{t-1}$. From the discussion preceding the lemma, we know that reduction mod $\pi^{t-1}$ is $[K_0:K_1]$-to-1 when restricted to $A$. Since by assumption $[K_0:K_1]<q$, the $H_{t-1}$-orbit of any $r\in A$ has size less than $q$. It is then immediate that the subgroup of pure translations cannot be in $H_{t-1}$.

Now fix $x_0\in\O_k$ and consider the subgroup of dilations of depth $t-1$ about $x_0$. By the discussion before this lemma,  the image of $A$ in $\O_k/\pi\cong\F_q$ has size divisible by $p\geq2$ elements, so we may pick $r_0\in A$ such that $r_0\not\equiv x_0\bmod\pi$. Then
\[
(1+\pi^{t-1}c)r_0-\pi^{t-1}cx_0=r_0+\pi^{t-1}c(r_0-x_0)
\]
takes on at least $q$ distinct values mod $\pi^t$ as $c$ ranges through the residue classes in $\F_q$. So this subgroup cannot be in $H_{t-1}$ either.
\end{proof}

We will show that the index $[(\O_k/\pi^t)^\times:J_t]$ is large via contradiction to Lemma \ref{forbiddenSubgroup}. In other words, if the index of $J_t$ in $(\O_k/\pi^t)^\times$ is too small, meaning that there are lots of (unit) linear coefficients of the affine-linear maps produced by Galois actions, then we will be able to construct one of the ``forbidden" $\F_p$-subspaces in the lemma. First, we get a basic bound. For positive integers $j$, set $U_j\coloneqq 1+\pi^j\O_k$.

\begin{lemma}\label{modeDepthGen}
Let $J\subseteq\O_k^\times$ be the preimage of $J_t$ under $\O_k^\times\to(\O_k/\pi^t)^\times$, so its index in $\O_k^\times$ is some $p'p^h$ where $p'|q-1$ (so is coprime to $p$). Then $U_{e_\pi h+e_\pi+1}\subseteq J$. In particular, for any $i\geq e_\pi h+e_\pi+1$, we may find a unit $u_i\in J$ such that $v_\pi(u_i-1)=i$.
\end{lemma}
\begin{proof}
Note that $[U_{e_\pi+1}:J\cap U_{e_\pi+1}]|p^h$, because the index divides $[\O_k^\times:J]=p'p^h$, and taking $p$-adic logarithms $U_{e_\pi+1}\xra{\log}\pi^{e_\pi+1}\O_k$ shows that quotients of finite index must be $p$-groups. Hence $(U_{e_\pi+1})^{p^h}\subseteq J$. On the other hand, considering $p$-adic logarithms again shows that the $p^h$-power map gives an isomorphism of groups $U_{e_\pi+1}\xra{(\cdot)^{p^h}}U_{e_\pi h+e_\pi+1}$, as desired.
\end{proof}

The $p$-fold composition of $r\mapsto ur+b$ is given by
\[
r\mapsto u^pr+b\frac{u^p-1}{u-1},
\]
where the fraction is understood as $p$ if $u=1$. Then
\begin{equation}\label{squareDepthGen}
d\left(u^p, b\frac{u^p-1}{u-1}\right)=\min\left(v_\pi(u^p-1),v_\pi\left(b\frac{u^p-1}{u-1}\right)\right)=d(u,b)+v_\pi\left(\frac{u^p-1}{u-1}\right).
\end{equation}
Let $u\in U_{e_\pi+1}$ (here and below we will abuse notation by writing $U_{e_\pi+1}$ for both $1+\pi^{e_\pi+1}\O_k$ and its image in $\O_k/\pi^t$). Then $v_\pi((u^p-1)/(u-1))=v_\pi(p)=e_\pi$ if $u=1$, and otherwise
\[
v_\pi\left(\frac{u^p-1}{u-1}\right)=v_\pi(((u-1)+1)^p-1)-v_\pi(u-1)=e_\pi+v_\pi(u-1)-v_\pi(u-1)=e_\pi.
\]
Hence $d\left(u^p, b\frac{u^p-1}{u-1}\right)=d(u,b)+e_\pi$. We will therefore restrict our attention to the index $[U_{e_\pi+1}:U_{e_\pi+1}\cap J_t]\leq[(\O_k/\pi^t)^\times:J_t]$, because for affine-linear maps $u_\sigma r+b_\sigma$ coming from Galois elements where $u_\sigma\in U_{e_\pi+1}$, we understand the depths of the $p$-power iterates of $\sigma$ by this formula.

We will also find it necessary to track the ``leading coefficients" of the $u$ and $b$ that appear. Let $ur+b$ be an affine-linear map arising from $\sigma\in G_F$, and suppose that $d(\sigma)<t$. Define
\[
\lambda(\sigma)=\lambda(u,b)\coloneqq\left(\ol{\frac{u-1}{\pi^d}},\ol{\frac{b}{\pi^d}}\right)\in\F_q^2-\{(0,0)\}.
\]
Here the bar means reduction mod $\pi$, and by the depth-$d$ assumption the reductions make sense and cannot both be 0. Then the same binomial computation in the previous paragraph shows that, if in addition $d(\sigma)+e_\pi<t$,
\[
\lambda(\sigma^p)=\ol u\lambda(\sigma)
\]
where $u\in\O_k^\times$ is such that $p=u\pi^{e_\pi}$. In this language, we can rephrase Lemma \ref{forbiddenSubgroup} to say that $H_{t-1}$ cannot contain any subspace $V$ such that $\{\lambda(u,b):(u,b)\in V\text{ is not the identity}\}\cup\{(0,0)\}$ is an $\F_q$-line in $\F_q^2$.

We will now put the units $u_i\in U_i\subseteq J$, for $i\geq e_\pi h+e_\pi+1$, to good use. By definition, $u_i$ is the linear (unit) coefficient of some Galois automorphism $\sigma_i\in G_F$ acting on $\O_k/\pi^t$. Notice that the depth $d(\sigma_i)\leq v_\pi(u_i-1)=i$. We want to take compositions of these $\sigma_i$ to produce other Galois elements $\sigma_{good}$ whose associated affine-linear maps have depths greater than $e_\pi+1$ but also at most a linear function $B(h)<t$ of the index $h=v_p[(\O_k/\pi^t)^\times:J_t]$. By the computation (\ref{squareDepthGen}) and the ensuing discussion, we saw that the depth of the $p$th power of any Galois element (of depth less than $t-e_\pi$) is equal to the original depth plus $e_\pi$. So if we can get such Galois elements $\{\sigma_{good}\}$ whose depths are all less than $B(h)$ and cover all the residue classes mod $e_\pi$, then we can get Galois elements of any depth at least $B(h)$. The goal is then to show that the existence of too many of these elements that are translations or dilations would contradict Lemma \ref{forbiddenSubgroup}. This implies an upper bound for $t$ in terms of $B(h)$, which is our goal.

\begin{proposition}\label{depthBoundGen}
Retain notation as in Lemma \ref{modeDepthGen}. Then
\[
t\leq3e_\pi h+4e_\pi+2.
\]
\end{proposition}
\begin{proof}
Assume for the sake of contradiction that $t\geq 3e_\pi h+4e_\pi+3$. By Lemma \ref{modeDepthGen}, we may pick a Galois element $\sigma_0$, acting as $r\mapsto u_0r+b_0$, such that $v_\pi(u_0-1)=e_\pi h+e_\pi+1$.

We split into cases, depending on if $H$ contains a translation of small enough depth. We will frequently use the following commutator formula: for Galois elements $\sigma, \sigma'$ acting as $r\mapsto u_\sigma r+b_\sigma$ and $r\mapsto u_\sigma' r+b_\sigma'$, the commutator $\sigma\sigma'\sigma^{-1}(\sigma')^{-1}$ acts as
\[
r\mapsto r+(u_\sigma-1)b_\sigma'-(u_\sigma'-1)b_\sigma.
\]
Note that
\begin{equation}\label{commutatorDepth}
d(\sigma\sigma'\sigma^{-1}(\sigma')^{-1})=v_\pi((u_\sigma-1)b_\sigma'-(u_\sigma'-1)b_\sigma)\geq\min(v_\pi(u_\sigma-1)+v_\pi(b_\sigma'),v_\pi(u_\sigma'-1)+v_\pi(b_\sigma)).
\end{equation}

\textbf{Case 1:} There exists $\tau\in H$ acting as $(1,b)$ such that $d(\tau)=v_\pi(b)\leq t-1-(e_\pi h+e_\pi+1)$.\\
In this case, choose $i$ such that $e_\pi h+e_\pi+1\leq i\leq t-1-v_\pi(b)$ and $i+v_\pi(b)\equiv t-1\bmod e_\pi$. By Lemma \ref{modeDepthGen}, for any $c\in\F_q^\times$, there is a Galois element $\sigma_{i,c}$ acting as $r\mapsto u_{i,c}r+b_{i,c}$, where $v_\pi(u_{i,c}-1)=i$ and the leading $\F_q^\times$-coefficient in the $\pi$-adic expansion of $u_{i,c}-1$ is $c$. Then $\tau'\coloneqq \sigma_{i,c}\tau\sigma_{i,c}^{-1}\tau^{-1}$ acts as $r\mapsto r+(u_{i,c}-1)b$, which has depth $i+v_\pi(b)\leq t-1$ and $\lambda(1,(u_{i,c}-1)b)=(0,c\cdot\ol{b/\pi^{v_\pi(b)}})$. Then taking an appropriate $p^j$-th power of $\tau'$, it has depth exactly $t-1$ and
\[
\lambda((\tau')^{p^j})=\ol u^j(\lambda(\tau'))=\left(0,c\cdot{\ol u}^j\cdot\ol{\frac{b}{\pi^{v_\pi(b)}}}\right).
\]
By varying $c$ among elements in $\F_q^\times$, we see that $H_{t-1}$ contains the subgroup of pure translations (along with the identity map on $\O_k/\pi^t$ corresponding to the $c=0$ case), contradicting Lemma \ref{forbiddenSubgroup}.

\textbf{Case 2:} For all $\tau\in H$ acting as $(1,b)$, $d(\tau)=v_\pi(b)\geq t-(e_\pi h+e_\pi+1)$.\\
In this case, consider a Galois element $\sigma_0$ which acts as $(u_0,b_0)$ where $v_\pi(u_0-1)=e_\pi h+e_\pi+1$ and the leading $\F_q^\times$-coefficient of the $\pi$-adic expansion of $u_0-1$ is $c_0$. For $e_\pi h+e_\pi + 1 \leq i \leq e_\pi h + 2e_\pi$ and $c\in\F_q^\times$, consider Galois elements $\sigma_{i,c}$ acting as $r\mapsto u_{i,c}r+b_{i,c}$, where $v_\pi(u_{i,c}-1)=i$ and the leading $\F_q^\times$-coefficient in the $\pi$-adic expansion of $u_{i,c}-1$ is $c$. Note that
\begin{equation*}
\begin{split}
\min\left(v_\pi\left(u_{i,c}-1\right),v_\pi\left(\frac{(u_{i,c}-1)b_0}{u_0-1}\right)\right)=v_\pi\left(\frac{u_{i,c}-1}{u_0-1}\right)+\min(v_\pi(u_0-1),v_\pi(b_0))=i-(e_\pi h+e_\pi+1)+d(\sigma_0)\leq i.
\end{split}
\end{equation*}
Also,
\[
v_\pi\left(\frac{(u_0-1)b_{i,c}-(u_{i,c}-1)b_0}{u_0-1}\right)\geq t-2(e_\pi h+e_\pi+1),
\]
by our assumption in this Case 2 and the fact that $\sigma_0\sigma_{i,c}\sigma_0^{-1}\sigma_{i,c}^{-1}$ is a translation whose constant is the numerator.

Since $i\leq e_\pi h+2e_\pi<t-2(e_\pi h+e_\pi+1)$ under the assumption that $t\geq 3e_\pi h+4e_\pi+3$, we deduce via the above equations and the identity
\[
\frac{(u_{i,c}-1)b_0}{u_0-1}+\frac{(u_0-1)b_{i,c}-(u_{i,c}-1)b_0}{u_0-1}=b_{i,c}
\]
that:
\[
d(\sigma_{i,c})=\min(v_\pi(u_{i,c}-1),v_\pi(b_{i,c}))=i-(e_\pi h+e_\pi+1)+d(\sigma_0),
\]
and
\[
\lambda(\sigma_{i,c})=\lambda\left(u_{i,c},\frac{(u_{i,c}-1)b_0}{u_0-1}\right)=\frac{c}{c_0}\lambda(\sigma_0).
\]
Now choose $i$ in our range $[e_\pi h+e_\pi + 1,e_\pi h + 2e_\pi]$ such that $i-(e_\pi h+e_\pi+1)+d(\sigma_0)\equiv t-1\bmod e_\pi$, and take an appropriate $p^j$-th power so that $d(\sigma_{i,c}^{p^j})=t-1$. Then $\lambda(\sigma_{i,c}^{p^j})=\ol u^j(c/c_0)\lambda(\sigma_0)$. By varying $c\in\F_q^\times$, we see that we get an $\F_q$-line of vectors in $H_{t-1}$, which contradicts Lemma \ref{forbiddenSubgroup} in the form of Remark \ref{forbiddenRemark}.
\end{proof}

\begin{corollary}\label{ramCorGen}
There is an explicit positive constant $C_\p$ depending only on $K$ (but not depending on the chosen place $v$ of $K_t$ above $p$), such that $p^{\max(0,\ceil{(t-C_\p)/3e_\pi})}$ divides $e(F/k)$.
\end{corollary}
\begin{proof}
Retain the previous notation and set $h=v_p[(\O_k/\pi^t)^\times:J_t]$, so by Proposition \ref{depthBoundGen}, we get $t\leq 3e_\pi h+4e_\pi+2$. Take $C_\p\coloneqq 4e_\pi+2$. From Lemma \ref{GaloisIndexGen}, $p^{\max(0,\ceil{(t-C_\p)/3e_\pi})}$ divides $e(F/k)$.
\end{proof}

\section{A $p$-adic valuation calculation and conclusion of the proof}\label{secFinal}

\textbf{For this section we will continue to assume that $a$ is wandering, $t\geq2$, and that $[K_0:K_1]<q$ (again, see Remark \ref{rmkReduction})}.

We will now use the local ramification bound obtained in Corollary \ref{ramCorGen} to extract information about the $\p$-adic valuations of the coefficients of $P(x)\in\O_K[x]$. If $t$ is larger than some fixed constant (depending on $f$ and $K$), then we will see in Lemma \ref{coeffValGen} that many of the coefficients of $P$ will have large $\p$-adic valuation. We then exploit this in Proposition \ref{miracleCongruence} and Corollary \ref{firstStepDrop} to get a $\bmod~q^2$ congruence between $P(x)^q$ and $P_1(f(x))$, so that we can apply the same P\'olya--Bertrandias rationality argument (as in Section \ref{prelim}) to their quotient. Since these polynomials have roots whose escape-rates are controlled by that of $a$, the rationality of $P_1(f(x))/P(x)^q$ would allow us to conclude that $[K_0:K_1]=q$, contradicting the assumption made in the previous paragraph. This will allow us to conclude the proof if $t$ is large, and if $t$ is small then our original Corollary \ref{pPowerCor} lets us conclude anyways.

Let $\Lambda$ be a positive integer to be determined later.

\begin{lemma}\label{tLarge}
Assume $(t-C_\p)/3e_\pi\geq f_\pi\Lambda$ and fix a place $v$ of $K_t$ over $p$; set $F=(K_t)_v$ and $L$ the maximal unramified subextension of $F/k$, as in Section \ref{secLT}. Then there is a subextension $E$ of $F/L$ which is abelian and totally ramified over $L$, of degree $q^{\Lambda}$. Moreover $E$ is a subextension of a Lubin--Tate extension of $L$.
\end{lemma}
\begin{proof}
By Lemma \ref{GaloisIndexGen} and the proof of Corollary \ref{ramCorGen}, $F\cap L^t_g$ is an abelian extension of $L$ and totally ramified of degree divisible by $p^{\ceil{(t-C_\p)/3e_\pi}}\geq q^{\Lambda}$. Then we can take an appropriate subfield $E$ of $F\cap L^t_g$ via the Galois correspondence.
\end{proof}

\begin{proposition}\label{traceGen}
Continue the notation and setting (e.g. $(t-C_\p)/3e_\pi\geq f_\pi\Lambda$) of Lemma \ref{tLarge}. Let $E'$ be a subextension of $E/L$ of degree $p^r$ over $L$, $0\leq r\leq f_\pi\Lambda$. Then the elements of the ideal $\tr_{E'/L}(\O_{E'})\subseteq\O_L$ have $\pi$-adic valuation at least $\floor{r/f_\pi}$.
\end{proposition}
\begin{proof}
This is a calculation with the ramification filtration. Let $G\coloneqq\Gal(L^t_g/L)$ (so $\#G=(q-1)q^{t-1}$) and $G'\coloneqq\Gal(E'/L)$. By \cite[Chapter IV, \S1, Proposition 4]{SerreLocal}, the different satisfies
\[
v_{E'}(\DD_{E'/L})=\sum^\infty_{i=0}(\#G'_i-1)=\#(G')^0\int_{-1}^\infty\left(1-\frac{1}{\#(G')^u}\right)du
\]
where $G'_i$ (resp. $(G')^u$) are the higher ramification groups of $G'$ in lower (resp. upper) numbering. By the computation of \cite[Proposition 6.14]{Yoshida}, $\#G_n=q^{t-i}$ for $q^{i-1}-1<n\leq q^i-1$, $1\leq i\leq t$. The lower jumps therefore appear at $0, q-1, q^2-1,\ldots$. So the upper jumps appear at the
\[
\varphi_G(q^i-1)=\frac{1}{(q-1)q^{t-1}}\sum^{q^i-1}_{j=1}\#G_j=\frac{1}{(q-1)q^{t-1}}\left(\sum^i_{j=1}(q^j-q^{j-1})q^{t-j}\right)=i
\]
for $i=0, 1, 2, \ldots,t-1$.

Since $G'$ is a quotient of $G$ we know that the jumps in the upper numbering of $G'$ are a subset of $\{0,1,\ldots,t-1\}$. Since $E'/L$ is totally ramified, $(G')^0=G'_0=G'$ has order $p^r$, and $G'_0/G'_1$ has order prime to the residue characteristic $p$ as a quotient of a $p$-group $G'$, so it must be trivial. Hence $G'_0=G'_1$, so $(G')^0=(G')^{\varphi(1)}$ and there is no upper jump at 0. We therefore have $\#(G')^u\geq p^r/q^j=p^{r-f_\pi j}$ for $j<u\leq j+1$ for all integers $j\geq0$, so that
\begin{align*}
\#(G')^0\int_{-1}^\infty\left(1-\frac{1}{\#(G')^u}\right)du&\geq\#(G')^0\int_{-1}^{\floor{r/f_\pi}}\left(1-\frac{1}{\#(G')^u}\right)du\\
&\geq p^r-1+\sum_{j=0}^{\floor{r/f_\pi}-1}\left(p^r-q^j\right)\\
&=(\floor{r/f_\pi}+1)p^r-1-\frac{q^{\floor{r/f_\pi}}-1}{q-1}\\
&\geq(\floor{r/f_\pi}+1)p^r-1-(p^r-1)\\
&=\floor{r/f_\pi}p^r
\end{align*}
From the definition of the different ideal we then have
\[
v_{\pi}(\tr_{E'/L}(\O_{E'}))\geq\floor{v_{E'}(\DD_{E'/L})/e(E'/L)}\geq\floor{r/f_\pi},
\]
as desired.
\end{proof}

Let's now look at the minimal polynomial $P(x)$ of $a$, which is
\[
P(x)=\prod_{w|p}N_{K(a)_w/k}(x-a)=\prod_{v|p}\left(\prod_{w|v}N_{K(a)_w/k}(x-a)\right)
\]
where $v$ runs over all places of $K_t$ above $p$ and $w$ runs over all places of $K(a)$ above $v$. Fix $v$ and look at the inner product, which we write as
\[
P_v(x)\coloneqq N_{L/k}\circ N_{E/L}\left(\prod_{w|v}N_{K(a)_w/E}(x-a)\right),
\]
where $L$ and $E$ are as in the setting of Lemma \ref{tLarge} (they depend on $v$ but not on $w$, so we suppress the notation).

Let's analyze the norm $N_{E/L}$ of a polynomial $R(x)=\sum^d_{i=0}b_ix^i\in\O_E[x]$. By definition we have
\[
N_{E/L}(R(x))=\prod_{\sigma\in\Gal(E/L)}\sigma(R(x)).
\]
So $\deg N_{E/L}(R(x))=q^{\Lambda}d$ is divisible by $q^{\Lambda}$. Next, the $r$th coefficient (i.e. the coefficient of the degree-$r$ term) of $N_{E/L}(R(x))$ is a sum of terms $y_S\coloneqq\prod_{\sigma\in\Gal(E/L)}\sigma(b_{S(\sigma)})$, over all functions $S$ where each $S(\sigma)\in\{0,1,\ldots,d\}$ and $\sum_{\sigma\in\Gal(E/L)}S(\sigma)=r$. The natural left action of $\Gal(E/L)$ on the set of such functions $S$ partitions them into $\Gal(E/L)$-orbits, and the stabilizer $H_S\subseteq\Gal(E/L)$ of any given $S$ has $\#H_S$ a power of $p$ and also $\#H_S|r$ (since $S$ takes the same value on any right coset of $H_S$ in $\Gal(E/L)$). Therefore $\#H_S|p^{v_p(r)}$ and the contribution to the coefficient from the $\Gal(E/L)$-orbit of $S$ is precisely $\sum_{\tau\in\Gal(E/L)/H_S}\tau(y_S)=\tr_{E^{H_S}/L}(y_S)$. Since
\[
[E^{H_S}:L]\geq p^{\max(0,\Lambda f_\pi-v_p(r))},
\]
we conclude from Proposition \ref{traceGen} that the $r$th coefficient of $N_{E/L}(R(x))$ has $\pi$-adic valuation at least $\max(0,\Lambda-\ceil{v_p(r)/f_\pi})$.

Moreover, a product of polynomials, each factor with the property that its $r$th coefficient has $\pi$-adic valuation at least $\max(0,\Lambda-\ceil{v_p(r)/f_\pi})$, continues to enjoy this property. Indeed, when we expand the $r$th coefficient of the product as a sum of products of coefficients $c^{(1)}_{i_1}\cdots c^{(m)}_{i_m}$ from each of the factor polynomials where $i_1+\ldots+i_m=r$, at least one of the $i_k$'s has $p$-adic valuation at most $v_p(r)$, so that $v_\pi(c^{(k)}_{i_k})\geq\max(0,\Lambda-\ceil{v_p(r)/f_\pi})$. As $L/k$ is unramified, we conclude that $P_v(x)$ also has the property that its $r$th coefficient has $\pi$-adic valuation at least $\max(0,\Lambda-\ceil{v_p(r)/f_\pi})$ in $\O_k$. For the same reason, we conclude in the global case that:

\begin{lemma}\label{coeffValGen}
Continue the notation and assumption $(t-C_\p)/3e_\pi\geq f_\pi\Lambda$ of Lemma \ref{tLarge}. With $n=\deg(P)$, we have $q^{\Lambda}|n$ and $P(x)$ has the property that its $r$th coefficient has $\p$-adic valuation at least $\max(0,\Lambda-\ceil{v_p(r)/f_\pi})$.
\end{lemma}

We now have the necessary ingredients to obtain our \emph{second} $\p$-adic congruence.

\begin{proposition}\label{miracleCongruence}
Suppose $(t-C_\p)/3e_\pi\geq f_\pi\Lambda$. Set
\[
M(\Lambda)\coloneqq\min_{i\in\N}\max(i,\Lambda+i-e_\pi\cdot v_p(i!)).
\]
Then
\begin{equation}\label{secondCongruence}
P(x)^q\equiv P_1(f(x))\bmod\p^{M(\Lambda)}\O_K[x].
\end{equation}
\end{proposition}
\begin{proof}
Write $P(x)=x^n+c_{n-1}x^{n-1}+\ldots+c_0=\prod^n_{i=1}(x-\beta_i)$, and recall $P_1(x)=\prod^n_{i=1}(x-f(\beta_i))$.

Because $f(x)\equiv x^q\bmod\p$ and $x^q-y^q\equiv(x-y)^q\bmod p$, we can write $f(x)-f(y)=(x-y)^q+Q(x,y)$ for some $Q(x,y)\in\p\O_K[x,y]$. Then
\[
P_1(f(x))=\prod^n_{i=1}(f(x)-f(\beta_i))=\prod^n_{i=1}((x-\beta_i)^q+Q(x,\beta_i))=P(x)^q\prod^n_{i=1}\left(1+\frac{Q(x,\beta_i)}{(x-\beta_i)^q}\right).
\]
Expanding the right-hand side, we get
\[
P_1(f(x))=P(x)^q+\sum^n_{i=1}P(x)^qe_i(V_1,\ldots,V_n),
\]
where $e_i$ is the $i$th elementary symmetric polynomial, and $V_m(x)\coloneqq Q(x,\beta_m)/(x-\beta_m)^q$.

To get at $e_i(V_1,\ldots,V_n)$, we will use the Newton identities. Let $p_r\in\O_K$, $r\geq0$ be the $r$th power sum of the roots of $P(x)$. By the recursive Newton identities expressing the power sums in terms of the elementary symmetric polynomials, we can deduce, using Lemma \ref{coeffValGen}, that the $p_r$ all have $\p$-adic valuation at least $\Lambda$ (including $p_0$, since $q^\Lambda|n$). Also, let $p'_r$ be the $r$th power sum of the $V_m$'s.

For any $1\leq m\leq n$, note that $P(x)^{qi}\left(Q(x,\beta_m)/(x-\beta_m)^q\right)^i$ is a polynomial in $\p^i\O_K[x,\beta_m]$, because $Q(x,y)\in\p\O_K[x,y]$ and both $P(x)$ and $x-\beta_m$ are monic (apply Gauss's lemma). Therefore we can write it as $\sum_jW_{i,j}(x)\beta_m^j$, where $W_{i,j}(x)\in\p^i\O_K[x]$ does not depend on $m$ or $\beta_m$. Therefore
\[
P^{qi}p_i'(x)=\sum_{m=1}^n\sum_jW_{i,j}(x)\beta_m^j=\sum_jW_{i,j}(x)p_j
\]
has all coefficients with $\p$-adic valuation at least $\Lambda+i$.

The upshot is that by Newton's identities again applied to the $P^{qi}p_i'(x)$, all coefficients in $P^{qi}e_i(V_1,\ldots,V_n)$ have $\p$-adic valuation at least $\Lambda+i-v_\pi(i!)=\Lambda+i-e_\pi\cdot v_p(i!)$. Trivially from $Q(x,y)\in\p\O_K[x,y]$, the coefficients also have $\p$-adic valuation at least $i$. By Gauss's lemma again, because $P^{qi}(x)$ is a monic polynomial, the coefficients in the \emph{$\O_K$-polynomial} $P(x)^qe_i(V_1,\ldots,V_n)$ likewise have $\p$-adic valuation at least $\max(i,\Lambda+i-e_\pi\cdot v_p(i!))$. Therefore with $M(\Lambda)$ as defined in the proposition, the claim follows.
\end{proof}

\begin{example}\label{noncongruence}
At least some of the Lubin--Tate hypotheses on $f$ really are necessary for Proposition \ref{miracleCongruence} to hold (which we can think of as the culmination of the Lubin--Tate part of the argument). For instance, consider $f(x)=x^2+x\in\Q[x]$. This is PCB but not PCF, although it is also not Lubin--Tate. We will show that for every $m\geq1$, there is an algebraic integer $b_m$ such that $t(b_m)\geq m+1$, and for $P_{0,m}$ and $P_{1,m}$ defined analogously to $P_0$ and $P_1$ for $a$, we have $P_{1,m}(f(x))\not\equiv P_{0,m}(x)^2\bmod4$.

Consider the plane curve $\fit{m}(X)+\fit{m}(Y)+1=0$ over $\Q$. One can check via the Jacobian criterion that its projective closure is smooth, hence geometrically irreducible. Changing variables $Y=U/X$ and clearing denominators, we get that $X^{2^m}(\fit{m}(X)+\fit{m}(U/X)+1)$ is geometrically irreducible, in particular irreducible over $\Q(U)$. By the Hilbert irreducibility theorem \cite[Theorem 3]{friedHilbIrred} we may find some \emph{positive even integer} $u$ such that $X^{2^m}(\fit{m}(X)+\fit{m}(u/X)+1)$ is irreducible. Let $b_m$ be a root of this polynomial (in particular $b_m\not=0$). Then $\fit{m}(b_m)+\fit{m}(u/b_m)=-1$, so because $f(x)=x^2+x$, $\fit{m+1}(b_m)=\fit{m+1}(u/b_m)$. Because $\fit{m}(b_m)\not=\fit{m}(u/b_m)$ as otherwise the common value is $-1/2$ which is not integral, this implies that there is a full degree-2 drop at time $m+1$ and thus $t(b_m)\geq m+1$. Now since $u$ is even, $P_{0,m}(x)\equiv x^{2^m}(\fit{m}(x)+1)\bmod2$. Hence
\[
P_{1,m}(f(x))-P_{0,m}(x)^2=P_{0,m}(x)(P_{0,m}(-1-x)-P_{0,m}(x))\equiv P_{0,m}(x)(P_{0,m}(1+x)-P_{0,m}(x))\bmod2
\]
\[
\equiv P_{0,m}(x)((x^{2^m}+1)(\fit{m}(x)+1)-x^{2^m}(\fit{m}(x)+1))\equiv x^{2^m}(\fit{m}(x)+1)^2\bmod2.
\]
But the right hand side cannot be 0 mod 2 since there is an $x^{2^m}$ term.

Of course, $f(x)\not\equiv x^2\bmod2$, and the Frobenius--lifting property is already needed for the proof of the earlier congruence Lemma \ref{modPCongruence}. It is unclear to us whether an analogue of Proposition \ref{miracleCongruence} holds (perhaps with some other function of $t$) if we retain the condition that $f$ is a lift of the Frobenius mod $\p$, but no longer require $v_\p(f'(0))=1$.
\end{example}

\textbf{We now take}
\begin{equation}
\Lambda=\left\lceil\frac{\max(2e_\pi^2f_\pi, f_\pi(2pe_\pi-e_\pi))}{p-1}\right\rceil.
\end{equation}
If $e_\pi>p-1$ and $i\leq 2e_\pi f_\pi$, then by Legendre's formula
\[
\Lambda+i-e_\pi\cdot v_p(i!)>\frac{2e_\pi^2f_\pi}{p-1}+i-\frac{e_\pi i}{p-1}\geq\frac{2e_\pi^2 f_\pi}{p-1}-2e_\pi f_\pi\left(\frac{e_\pi}{p-1}-1\right)\geq 2e_\pi f_\pi.
\]
So in either case $i\leq2e_\pi f_\pi$, $i>2e_\pi f_\pi$, it follows that $M(\Lambda)\geq2e_\pi f_\pi$.

On the other hand, if $e_\pi\leq p-1$ and $i\leq 2e_\pi f_\pi$,
\[
\Lambda+i-e_\pi\cdot v_p(i!)>\frac{(2pe_\pi-e_\pi)f_\pi}{p-1}+i-\frac{e_\pi i}{p-1}=2e_\pi f_\pi+\frac{e_\pi f_\pi}{p-1}+i\left(1-\frac{e_\pi}{p-1}\right)\geq2e_\pi f_\pi+1.
\]
Again, in any case it follows that $M(\Lambda)\geq2e_\pi f_\pi$.

The new congruence (\ref{secondCongruence}) can now be used in the P\'olya--Bertrandias criterion.

\begin{corollary}\label{firstStepDrop}
Suppose $(t-C_\p)/3e_\pi\geq f_\pi\Lambda$. Then there exists a positive constant $C_2$, depending only on $f$ and $K$, such that
\[
n\e(a)\geq C_2.
\]
\end{corollary}
\begin{proof}
By Proposition \ref{miracleCongruence} and the above computation $M(\Lambda)\geq2e_\pi f_\pi$, we have $s(x)\coloneqq P_1(f(x))\equiv P(x)^q\bmod(\p^{2e_\pi f_\pi}=q^2\O_K)$. So, as in the proof of Corollary \ref{modpiCorGeneral},
\[
\sqrt[q]{s^*(1/x)/(P^q)^*(1/x)}\in\O_K\llbracket 1/x\rrbracket
\]
where $^*$ denotes the reciprocal polynomial. Note that by the functoriality of the Green's function $G_f$, the maximal escape-rate for a root of $s^*(1/x)$ is the same as $\e(a)$. An application of Corollary \ref{capacityProductCor} and the P\'olya--Bertrandias criterion shows that there exists $C_2>0$, depending only on $f$ and $K$, such that either $n\e(a)\geq C_2$ or $\sqrt[q]{s^*(1/x)/(P^q)^*(1/x)}$ is a rational function.

In the latter case, we conclude that $P_1(f(x))$ is a perfect $q$th power. Therefore as $a$ is not a critical point of $f$ (because we assumed the critical points of $f$ are not integral above $p$, but $a$ is an algebraic integer), $a$ is a root of $P_1(f(x))$ with multiplicity $[K_0:K_1]$. This forces $[K_0:K_1]=q$, a contradiction to our assumption on $a$.
\end{proof}

We may now conclude the proof of Theorem \ref{main}.

\begin{theorem}[Theorem \ref{main}]\label{conclusionGen}
If $a$ is not preperiodic, then there is a positive constant $C_0>0$, depending only on $f$ and $K$, such that
\[
n\e(a)\geq C_0.
\]
\end{theorem}
\begin{proof}
As explained previously in Remark \ref{rmkReduction}, we may assume without loss of generality that $[K_0:K_1]<q$.

Let $C_1$ be the positive constant appearing in the statement of Corollary \ref{pPowerCor}, and let $C_2$ be the positive constant appearing in the statement of Corollary \ref{firstStepDrop}. Pick $C_0\coloneqq\min(C_1/q^{3e_\pi f_\pi\Lambda+C_\p},C_2)$. Now, if the last degree-drop time $t$ satisfies $(t-C_\p)/3e_\pi\leq f_\pi\Lambda$, then Corollary \ref{pPowerCor} shows that $n\e(a)\geq C_1/p^{f_\pi(3e_\pi f_\pi\Lambda+C_\p)}=C_1/q^{3e_\pi f_\pi\Lambda+C_\p}\geq C_0$. Otherwise $(t-C_\p)/3e_\pi\geq f_\pi\Lambda$, and by Corollary \ref{firstStepDrop} we conclude that $n\e(a)\geq C_2\geq C_0$. In either case, $n\e(a)\geq C_0$ as desired.
\end{proof}

\newpage

\bibliographystyle{amsalpha}
\bibliography{papers}

@book{SilDynamics,
    AUTHOR = {Silverman, Joseph},
     TITLE = {The Arithmetic of Dynamical Systems},
    SERIES = {Graduate Texts in Mathematics},
VOLUME = {241},
 PUBLISHER = {Springer-Verlag, New York},
      YEAR = {2007},
     PAGES = {XVI, 511},
      ISBN = {978-1-4419-2417-9},
}

@article{DimitrovSchinzelZassenhaus,
      title={The Schinzel–Zassenhaus conjecture}, 
      author={Vesselin Dimitrov},
      year={2026},
      eprint={1912.12545},
      primaryClass={math.NT},
	journal = {Annals of Mathematics},
pages = {to appear}
}

@misc{MelloDobrowolski,
      title={Dobrowolski-type lower bounds for canonical heights of polynomials of Frobenius type}, 
      author={Jorge Mello},
      year={2026},
      eprint={2611.32713},
      archivePrefix={arXiv},
      primaryClass={math.NT},
      howpublished={\url{https://arxiv.org/abs/2611.32713}}, 
}

@book{amice,
  author    = {Yvette Amice},
  title     = {Les nombres p-adiques},
  year      = {1975},
  publisher = {Presses Universitaires de France},
  address   = {Paris},
}

@book{Ransford, place={Cambridge}, series={London Mathematical Society Student Texts}, volume = {28}, title={Potential Theory in the Complex Plane}, publisher={Cambridge University Press}, author={Ransford, Thomas}, year={1995}, collection={London Mathematical Society Student Texts}}

@article{HabeggerSchmidt1,
title={Lower Bounds for the Canonical Height of a Unicritical Polynomial and Capacity},
author = {Philipp Habegger and Harry Schmidt},
year = {2024},
journal = {Forum of Mathematics, Sigma},
volume = {12:e45},
pages = {1--20},
doi = {10.1017/fms.2023.112}
}

@misc{HabeggerSchmidt2,
      title={Dynamical Canonical Heights and Finite Trees}, 
      author={Philipp Habegger and Harry Schmidt},
      year={2026},
      eprint={2608.00774},
      archivePrefix={arXiv},
      primaryClass={math.NT},
      howpublished={\url{https://arxiv.org/abs/2608.00774}}, 
}

@misc{canginiRelative,
      title={A relative Schinzel-Zassenhaus bound for the polynomial $T^2 - 1$}, 
      author={Alessio Cangini},
      year={2026},
      eprint={2610.28782},
      archivePrefix={arXiv},
      primaryClass={math.NT},
      howpublished = {\url{https://arxiv.org/abs/2610.28782}}, 
}

@article{Yoshida,
author = {Teruyoshi Yoshida},
title = {Local Class Field Theory via Lubin-Tate Theory},
pages = {411--438},
journal = {Annales de la Facult\'e des sciences de Toulouse: Math\'ematiques},
year = {2008},
volume = {17},
number = {2},
doi = {10.5802/afst.1188}
}

@book{SerreLocal,
  author    = {Serre, Jean-Pierre},
  title     = {Local Fields},
  series    = {Graduate Texts in Mathematics},
  volume    = {67},
  publisher = {Springer-Verlag},
  address   = {New York},
  year      = {1979},
  note      = {Translated from the French by Marvin Jay Greenberg},
  isbn      = {978-0-387-90424-5}
}

@article{friedHilbIrred,
author = {Michael Fried},
title = {On Hilbert's Irreducibility Theorem},
volume = {6},
issue = {3},
journal = {Journal of Number Theory},
year = {1974},
pages = {211--231},
doi = {10.1016/0022-314X(74)90015-8}
}

\end{document}